\documentclass[11pt,a4paper]{article}
\usepackage[T1]{fontenc}
\usepackage{lmodern}
\usepackage{amsmath,amssymb,amsthm,mathtools}
\usepackage[margin=28mm]{geometry}
\usepackage{microtype}
\usepackage{tikz,placeins}
\usetikzlibrary{calc,arrows.meta}
\usepackage[hidelinks]{hyperref}
\hypersetup{pdftitle={A bound on the size of PK line arrangements in RP²},pdfauthor={Dmitri Panov}}
\newtheorem{theorem}{Theorem}[section]
\newtheorem{lemma}[theorem]{Lemma}
\newtheorem{proposition}[theorem]{Proposition}
\newtheorem{corollary}[theorem]{Corollary}
\theoremstyle{definition}
\newtheorem{definition}[theorem]{Definition}
\theoremstyle{remark}
\newtheorem{remark}[theorem]{Remark}
\newcommand{\R}{\mathbb R}

\newcommand{\RP}{\mathbb {RP}}
\newcommand{\PP}{\mathbb P}
\newcommand{\LL}{\mathcal L}
\allowdisplaybreaks[2]
\makeatletter
\renewcommand{\@maketitle}{%
  \begin{center}
    {\LARGE\@title\par}
    \bigskip{\large\@author\par}
    \ifx\@date\@empty\else
      \medskip{\large\@date\par}
    \fi
  \end{center}
  \bigskip}
\newcommand{\introparagraph}{\@startsection{paragraph}{4}{\z@}%
  {2ex plus .5ex minus .2ex}{-1em}{\normalfont\normalsize\bfseries}}
\makeatother
\title{A bound on the size of PK line arrangements in $\RP^2$}
\author{Dmitri Panov}
\date{}
\begin{document}
\maketitle
\begin{abstract}
We prove that every real polyhedral K\"ahler line arrangement in $\RP^2$ has at most $186$ lines. The proof uses the correspondence between real PK arrangements and Euclidean $\vee$-systems established in \cite{DPV}. We show first that the number of nontriple vertices of a real PK arrangement $\LL$ is bounded by $4|\LL|-3$. As a result, sufficiently large PK arrangements are forced to have \emph{regular} triple vertices, namely triple points whose six neighbours are also triple points. Using the $\vee$-conditions, we show that the star of a regular triple vertex is centrally symmetric with respect to the corresponding Euclidean metric. We deduce that the stars of distinct regular triple vertices are disjoint. This gives an upper bound on the number of triple points and hence on $|\LL|$.

\end{abstract}

\section{Introduction}
An arrangement of lines $L_1,\ldots,L_n$ in $\mathbb{CP}^2$ with weights $\omega_i\in(0,1)$ is called a \emph{polyhedral K\"ahler (PK) line arrangement} if $\mathbb{CP}^2$ admits a flat K\"ahler metric with singular locus $\bigcup_i L_i$ and cone angle $2\pi(1-\omega_i)$ along each $L_i$. PK arrangements were introduced in \cite{Panov}. For a given line arrangement, the PK weights are characterised by one linear equation, a system of linear inequalities and equality in the quadratic Bogomolov--Gieseker inequality \cite[Theorems~1.11 and~1.12]{Panov}.

A PK arrangement is called \emph{real} if it is the complexification of a line arrangement $\LL=\{L_1,\ldots,L_n\}$ in $\RP^2$. Such arrangements are simplicial by \cite[Theorems~1.2 and~1.6]{DPV} (this can also be deduced from \cite[Section~4.1]{PanovH}).

Up to projective equivalence, only $17$ line arrangements in $\RP^2$ are known to admit PK weights. The largest has $31$ lines \cite[Proposition~12.3 and Table~1]{DPV}. Each is a reflection arrangement or a restriction of one \cite[proof of Theorem~2]{FV}. As a step towards proving that this list is complete, we establish the following bound.

\begin{theorem}\label{thm:main}
Every real PK line arrangement in $\RP^2$ has at most $186$ lines.
\end{theorem}

De Borbon and Veselov \cite[Theorem~1.1]{BV} proved that, up to projective equivalence, only finitely many line arrangements in $\RP^2$ admit PK weights. They give no explicit bound on the number of lines \cite[Remark~7.13]{BV}. An essential ingredient in their proof is the infinitesimal projective rigidity of these arrangements \cite[Theorem~6.1]{BV}.

\introparagraph{$\vee$-systems.}
Our proof uses the Euclidean $\vee$-system associated with $\LL$ in \cite{DPV}. $\vee$-systems were introduced by Veselov \cite{Veselov} in his study of the generalised WDVV equations.

\begin{definition}[{\cite[Definitions~2.1 and~5.2]{DPV}}]\label{def:vee}
A \emph{Euclidean $\vee$-system} in $\R^3$ is a finite set $\mathcal A\subset\R^3\setminus\{0\}$ of pairwise nonproportional vectors satisfying the following conditions. In (V2) and (V3), $\Pi$ denotes any plane through the origin.
\begin{enumerate}
\setlength{\itemsep}{2pt}
\setlength{\parsep}{0pt}
\item[(V1)] $\sum_{\alpha\in\mathcal A}(x\cdot\alpha)^2=|x|^2$ for all $x\in\R^3$.
\item[(V2)] If $|\mathcal A\cap\Pi|\ge3$, then the quadratic form $\sum_{\alpha\in\mathcal A\cap\Pi}(x\cdot\alpha)^2$ is proportional to $|x|^2$ on $\Pi$.
\item[(V3)] If $\Pi$ contains exactly two vectors of $\mathcal A$, they are orthogonal.
\end{enumerate}
The system is \emph{irreducible} if no plane through the origin contains all but one of its vectors.
\end{definition}

By \cite[Theorems~1.1 and~1.2]{DPV}, we can choose a Euclidean structure on $\R^3$ and an irreducible Euclidean $\vee$-system $\mathcal A=\{\alpha_1,\ldots,\alpha_n\}$ such that
\[
 L_i=\PP(\alpha_i^\perp),\qquad |\alpha_i|^2=\omega_i.
\]
Conversely, every such system gives a real PK arrangement. Hence Theorem~\ref{thm:main} is equivalent to the bound $|\mathcal A|\le186$ for irreducible Euclidean $\vee$-systems in $\R^3$.

The lines of $\LL$ through $[u]$ correspond precisely to the vectors in $\mathcal A\cap u^\perp$. Thus (V2) applies at points of multiplicity at least three and (V3) at double points.

We fix this Euclidean structure throughout and equip $\RP^2$ with the round metric induced by the unit sphere. For $o=[e]$, let $R_o$ be the rotation through $\pi$ about the axis $\R e$. We use the same notation for the induced \emph{reflection at $o$} in $\RP^2$.

\introparagraph{Arrangement conventions.}
A \emph{vertex} is an intersection point of two or more arrangement lines. Two vertices are \emph{neighbours} if they are joined by an arrangement edge. A \emph{chamber} is a connected component of $\RP^2\setminus\bigcup_{i=1}^n L_i$. Since $\LL$ is simplicial, each chamber is an open triangle. The \emph{star} of a vertex is the union of the closures of the chambers incident to it. A \emph{regular triple vertex} is a triple point whose neighbours are all triple points.

For example, the lines containing the sides and long diagonals of a regular hexagon, together with the line at infinity, give the arrangement $A(10,3)$ pictured in \cite[p.~10]{Grunbaum}. It admits PK weights \cite[Table~1]{DPV}. The centre of the hexagon is the only regular triple vertex among the $17$ known arrangements.

\introparagraph{Plan of the paper.}
Section~\ref{sec:local} gives a quadratic lower bound for the total number of vertices and a linear upper bound for the sum of the multiplicities of the nontriple vertices. Thus for large $n$ almost all vertices would be regular triple vertices. In Sections~\ref{conic-section} and~\ref{sec:metric-star} we use a conic through the six neighbours of such a vertex to prove that its star is centrally symmetric. These symmetries force the stars of distinct regular triple vertices to be disjoint (Section~\ref{sec:overlap}). Each of these stars contains seven vertices, so at most one vertex in seven can be a regular triple vertex. In Section~\ref{sec:count} we bound the number of triple vertices with a nontriple neighbour and then count ordered pairs of distinct lines to obtain $n\le186$.

\introparagraph{Acknowledgements.}
The author thanks Sasha Veselov and Guillaume Tahar for discussions and Martin de Borbon for encouraging him to make this paper available. He also thanks OpenAI for a grant under its \emph{ChatGPT for Academic Researchers} programme.

\introparagraph{AI disclosure.}
This paper was written over several months in discussion with ChatGPT and Claude. The author proposed the original strategy for the proof, and GPT worked out the details.\footnote{GPT also proposed an argument that would lower the bound from 186 to 109 and raise the page count from 9 to 23.} The author takes full responsibility for the correctness of the results and proofs.

\section{Multiplicities and nontriple vertices}\label{sec:local}

Let $m(x)$ be the number of lines of $\LL$ through $x\in\RP^2$ and $t_m$ the number of vertices of multiplicity $m\ge2$. Put $k=\sum_{m\ge2}t_m$. Sums over $x$ run over the vertices.

\begin{proposition}[Lower bound for the number of vertices]\label{prop:global}
For a real PK arrangement of $n$ lines, the total number $k$ of vertices satisfies
\begin{equation}\label{eq:global}
 k\ge\frac{n(n+3)}9+1.
\end{equation}
\end{proposition}
\begin{proof}
By Langer's inequality \cite[Proposition~11.3.1]{Langer} (see also \cite[Corollary~7.9]{Panov}), we have $\sum_x m(x)\ge n(n+3)/3$ if all multiplicities of the complexified arrangement are less than $2n/3$. Irreducibility of $\mathcal A$ rules out a near-pencil, since $n-1$ lines through $[u]$ would give $n-1$ vectors in $u^\perp$. As $\LL$ is simplicial, at least $m(x)$ lines avoid each vertex $x$ by \cite[Proposition~2.5]{stars}. Thus
\begin{equation}\label{eq:multiplicity-cap}
 m(x)\le n/2<2n/3.
\end{equation}

For a simplicial arrangement, Melchior's equality gives
\begin{equation}\label{eq:Melchior}
 \sum_x(m(x)-3)=-3,
 \qquad \sum_x m(x)=3k-3.
\end{equation}
Thus $3k-3\ge n(n+3)/3$, which gives \eqref{eq:global}.
\end{proof}

Let $H$ be the set of vertices of multiplicity at least four. The number of nontriple vertices is $s=t_2+|H|$. Put
\begin{equation}\label{eq:excess}
 E=\sum_{h\in H}(m(h)-4)=t_2-3-|H|,
\end{equation}
where the second equality follows from \eqref{eq:Melchior}.

For $x=[u]$, write $x^\perp=\PP(u^\perp)$. The \emph{polar point} of $L_i$ is $x_i=[\alpha_i]$, so that $L_i=x_i^\perp$.

\begin{proposition}[Nontriple vertices]\label{prop:incidence}
For a real PK arrangement of $n$ lines, the number $s$ of nontriple vertices satisfies
\begin{equation}\label{eq:nontriple}
 s\le4n-3.
\end{equation}
\end{proposition}
\begin{proof}
If $L_i\cap L_j$ is a double point, then $\alpha_i\perp\alpha_j$ by (V3), so $x_i\in L_j$. Distinct double points on $L_i$ give distinct lines through $x_i$. Summing over $i$ counts each double point twice. Since the $x_i$ are distinct, each $h\in H$ contributes its excess $m(h)-4$ at most once. Hence
\[
 2t_2\le\sum_{i=1}^n m(x_i)\le4n+E.
\]
By \eqref{eq:excess}, $s=2t_2-E-3\le4n-3$.
\end{proof}

By \eqref{eq:Melchior}, the nontriple vertices have total multiplicity $3s-3$. Since a vertex of multiplicity $m$ has $2m$ incident edges, at most $6s-6$ triple vertices have a nontriple neighbour. Thus all but at most $7s-6$ vertices are regular triple vertices.

\begin{remark}\label{rem:H4-double-points}
The real PK arrangement obtained by restricting the $H_4$ reflection arrangement to one of its hyperplanes has $n=31$ lines. Its nontriple vertices consist of $t_2=60=2n-2$ double points, six quintuple points and fifteen sextuple points \cite[Section~9.17]{SV}. Thus $s=81>5n/2$.
\end{remark}

\section{A conic through six neighbours}\label{conic-section}

In a simplicial arrangement other than a near-pencil, the star of a vertex $x$ is a convex projective polygon with $2m(x)$ distinct boundary vertices. These are the neighbours of $x$, and a boundary angle is straight precisely at a double neighbour \cite[Proposition~2.5]{stars}. In particular, the star of a regular triple vertex is a strictly convex hexagon.

Put $V=\R^3$, with the Euclidean structure fixed in the Introduction. For $L=L_i$ we also write $\omega_L=\omega_i$ and $\alpha_L=\alpha_i$. We call $\alpha_L$ the \emph{$\vee$-vector} associated with $L$. It is determined up to sign. For each triple point $v$ choose a unit lift $u_v$ and put
\[
 \lambda_v=\tfrac12\sum_{L\ni v}\omega_L,\qquad
 M_v=\sum_{L\ni v}\alpha_L\alpha_L^T.
\]
The three $\vee$-vectors associated with the lines through $v$ lie in $u_v^\perp$. By (V2), $M_v$ is scalar on this plane. Since $M_vu_v=0$ and $\operatorname{tr}(M_v)=2\lambda_v$, we have
\begin{equation}\label{conic-frame}
 M_v=\lambda_v(I-u_vu_v^T).
\end{equation}

Let $o$ be a regular triple vertex and list its neighbours $v_0,\ldots,v_5$ in cyclic order, with indices taken modulo six. Choose a unit lift $e$ of $o$ in a convex cone over the star. Since $o$ lies between the endpoints of each long diagonal, we can choose lifts $P_i$ of $v_i$ in this cone such that $P_i+P_{i+3}=2e$. Put $\mu_i=\lambda_{v_i}/|P_i|^2$.

\begin{lemma}\label{conic-neighbours}
The six neighbours of $o$ lie on a nondegenerate real conic. Their lifts $P_i$ form a centrally symmetric hexagon with centre $e$ in an affine plane $\Pi$ avoiding the origin. Moreover,
\begin{equation}\label{eq:opposite-ratios}
 \mu_i=\mu_{i+3}\qquad\text{for all }i.
\end{equation}
\end{lemma}

\begin{proof}
Since each neighbour is triple, the six sides and three long diagonals account for all arrangement lines through the neighbours. Each such line joins a vertex of even index to one of odd index. Its contribution to the alternating sum of the matrices therefore cancels, giving
\[
 \sum_{i=0}^5(-1)^iM_{v_i}=0.
\]
Taking the trace gives $\sum_i(-1)^i\lambda_{v_i}=0$. By \eqref{conic-frame},
$M_{v_i}=\lambda_{v_i}I-\mu_i P_iP_i^T$, so $\sum_i(-1)^i\mu_i P_iP_i^T=0$.
The entries of $XX^T$ are the quadratic monomials in the coordinates of $X$. Hence for every quadratic form $f$ on $V$ we have
\begin{equation}\label{eq:conic-alternating}
 \sum_{i=0}^5(-1)^i\mu_i f(P_i)=0.
\end{equation}

The space of quadratic forms on $V$ has dimension six, so some nonzero form vanishes at $P_0,\ldots,P_4$. By \eqref{eq:conic-alternating} it also vanishes at $P_5$, since $\mu_5>0$. The resulting conic is nondegenerate because no three vertices of the strictly convex hexagon are collinear.

Write the conic as $Q(X,X)=0$, with $Q$ a symmetric bilinear form. Since a long diagonal already meets the conic in two points distinct from $o$, we have $Q(e,e)\ne0$. Subtracting the equations for $P_i$ and $P_{i+3}=2e-P_i$ gives
\[
 0=Q(P_i,P_i)-Q(2e-P_i,2e-P_i)=4\bigl(Q(e,P_i)-Q(e,e)\bigr).
\]
Thus all six lifts lie in the affine plane $\Pi=\{X\in V:Q(e,X)=Q(e,e)\}$. As $P_i+P_{i+3}=2e$, the lifted hexagon is centrally symmetric about $e$.

Finally, fix $i$ and take $f$ to be the product of linear forms defining the two long diagonals that do not contain $v_i$. Both forms vanish at $e$, so $f(P_i)=f(2e-P_i)=f(P_{i+3})\ne0$. Only these two terms contribute to \eqref{eq:conic-alternating}, and they have opposite signs. This proves \eqref{eq:opposite-ratios}.
\end{proof}

\section{Reflection at a regular triple vertex}\label{sec:metric-star}
\begin{lemma}\label{lem:metric-star}
With respect to the Euclidean structure of the $\vee$-system, the reflection at a regular triple vertex $o$ interchanges opposite vertices and opposite sides of its star.
\end{lemma}

\begin{proof}
Let $\Pi$ be the plane of the lifted hexagon in Lemma~\ref{conic-neighbours}, and let $C$ be the orthogonal projection of the origin onto $\Pi$. It suffices to show that $C=e$, for then $\Pi$ is perpendicular to $\R e$ and $R_o$ acts on $\Pi$ by central symmetry about $e$.

Fix any pair of opposite vertices $P=P_i$ and $P'=P_{i+3}$. By \eqref{conic-frame}, for any nonzero vector $t$ parallel to $\Pi$ we have
\[
 t^TM_{[P]}t
 =\mu_i\bigl(|P|^2|t|^2-(P\cdot t)^2\bigr)
 =\mu_i|t|^2\operatorname{dist}(0,P+\R t)^2.
\]
By \eqref{eq:opposite-ratios}, the formula for $P'$ has the same coefficient. Put
$B(x,y)=x^T(M_{[P]}-M_{[P']})y$.
Since $\operatorname{dist}(0,\ell)^2=|C|^2+\operatorname{dist}(C,\ell)^2$ for every line $\ell\subset\Pi$, we obtain
\begin{equation}\label{eq:star-distance}
 B(t,t)=0\quad\Longleftrightarrow\quad
 \operatorname{dist}(C,P+\R t)=\operatorname{dist}(C,P'+\R t).
\end{equation}

Choose vectors $a,b$ along the two sides issuing from $P$, scaled so that $a+b=e-P$ (Figure~\ref{fig:lifted-hexagon}). This is possible since $e$ is interior to the hexagon. By central symmetry the sides at $P'$ are parallel to those at $P$. Thus at both vertices the $\vee$-vector associated with each side is perpendicular to either $a$ or $b$. The contributions of the common diagonal cancel, so $B(a,b)=0$.

For $t=a+b$ the two lines in \eqref{eq:star-distance} coincide with $PP'$. Thus $B(a+b,a+b)=0$. Since $B$ is symmetric and $B(a,b)=0$, we get
\[
 B(a-b,a-b)=B(a+b,a+b)=0.
\]

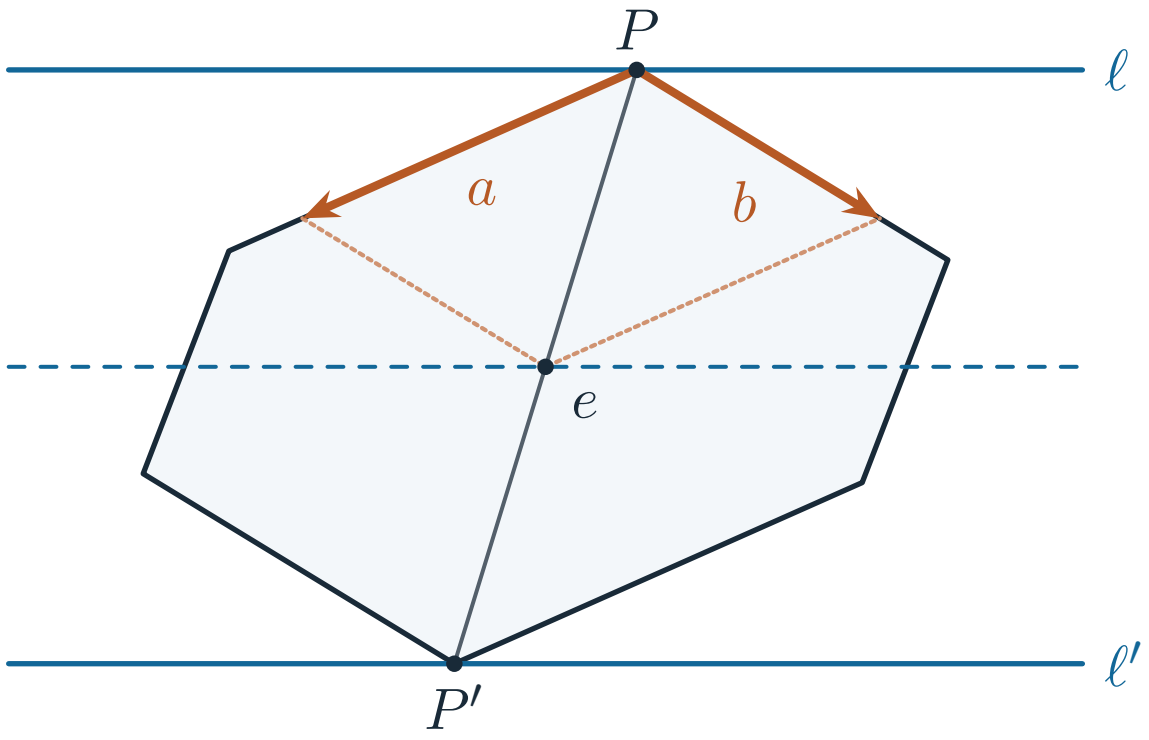
\begin{figure}[!ht]
\centering
\begin{tikzpicture}[x=1.34cm,y=1.19cm,line cap=round,line join=round,
    vector/.style={line width=1.58pt,-{Stealth[length=6.8pt,width=5.4pt]}}]
  \definecolor{ink}{HTML}{192A38}
  \definecolor{first}{HTML}{126798}
  \definecolor{second}{HTML}{B65925}
  \color{ink}
  \coordinate (e) at (0,0);
  \coordinate (P) at (.45,1.65);
  \coordinate (T) at ($(P)!2!(e)$);
  \coordinate (A) at (-1.2,.825);
  \coordinate (B) at (1.65,.825);
  \coordinate (U) at ($(P)!1.22!(A)$);
  \coordinate (V) at ($(P)!1.28!(B)$);
  \coordinate (W) at ($(U)!2!(e)$);
  \coordinate (Z) at ($(V)!2!(e)$);
  \filldraw[fill=first!5,draw=ink,line width=1pt] (P)--(U)--(Z)--(T)--(W)--(V)--cycle;
  \draw[first,line width=1pt] (-2.65,1.65)--(2.65,1.65) node[right] {$\ell$};
  \draw[first,line width=1pt] (-2.65,-1.65)--(2.65,-1.65) node[right] {$\ell'$};
  \draw[dashed,first,line width=.75pt] (-2.65,0)--(2.65,0);
  \draw[ink!75,line width=.75pt] (P)--(T);
  \draw[second!65,densely dotted,thick] (A)--(e)--(B);
  \draw[vector,second] (P)--(A) node[pos=.58,below right=0pt] {$a$};
  \draw[vector,second] (P)--(B) node[pos=.59,below left=0pt] {$b$};
  \fill (e) circle[radius=1.55pt] node[below right=1pt] {$e$};
  \fill (P) circle[radius=1.55pt] node[above] {$P$};
  \fill (T) circle[radius=1.55pt] node[below] {$P'$};
\end{tikzpicture}
\caption{The supporting lines $\ell,\ell'$ and the dashed line through $e$ are parallel to $a-b$.}
\label{fig:lifted-hexagon}
\end{figure}

The hexagon lies in the angle spanned by $a,b$ at $P$, so the line $\ell=P+\R(a-b)$ meets it only at $P$. By symmetry, $\ell'=P'+\R(a-b)$ meets it only at $P'$. The line midway between $\ell$ and $\ell'$ contains $e$ by symmetry and $C$ by \eqref{eq:star-distance}.

If $C\ne e$, repeating this construction at every vertex gives six distinct supporting lines parallel to $Ce$, one at each vertex. A convex polygon has only two supporting lines in any given direction. Hence $C=e$.
\end{proof}

\begin{corollary}\label{cor:parallel-side-weights}
Let $o$ be a regular triple vertex. In the affine chart $\RP^2\setminus o^\perp$, the lines containing opposite sides of its star are parallel and have equal weights.
\end{corollary}

\begin{proof}
The plane $\Pi$ of the preceding proof represents this affine chart. Since $R_o$ acts on $\Pi$ by central symmetry, opposite sides are parallel. Moreover, $|P_i|=|P_{i+3}|$, so \eqref{eq:opposite-ratios} gives $\lambda_v=\lambda_{v'}$ for opposite vertices $v,v'$. By \eqref{conic-frame},
\[
 R_o M_v R_o^T=M_{v'}.
\]
Write each summand $\alpha_L\alpha_L^T$ of $M_v$ or $M_{v'}$ as $\omega_L$ times the orthogonal projection onto $\R\alpha_L$. Conjugation by $R_o$ takes each projection at $v$ to the corresponding projection at $v'$. The common diagonal contributes the same term on both sides and cancels. The two remaining projections have distinct images and are therefore linearly independent. Hence the corresponding side weights agree.
\end{proof}

\section{Disjoint stars}\label{sec:overlap}

\begin{lemma}\label{lem:no-adjacent-regular-triple-vertices}
Two regular triple vertices of a real PK arrangement cannot be neighbours.
\end{lemma}

\begin{figure}[ht]
\centering
\begin{tikzpicture}[scale=1.55]
\coordinate (p) at (0,0);
\coordinate (q) at (1,0);
\coordinate (r) at (0.5,0.866025);
\coordinate (s) at (0.5,-0.866025);
\coordinate (a) at (-0.5,0.866025);
\coordinate (b) at (-1,0);
\coordinate (c) at (-0.5,-0.866025);
\coordinate (d) at (1.5,-0.866025);
\coordinate (e) at (2,0);
\coordinate (f) at (1.5,0.866025);
\fill[gray!7] (q)--(r)--(a)--(b)--(c)--(s)--cycle;
\fill[gray!7] (e)--(f)--(r)--(p)--(s)--(d)--cycle;
\draw[gray!65] (b)--(e);
\draw[gray!65] (b)--(a) (b)--(c) (a)--(p) (c)--(p);
\draw[gray!65] (p)--(r)--(q)--(s)--(p);
\draw[gray!65] (q)--(f)--(e)--(d)--(q);
\draw[thick] (-0.85,0.866025)--(1.85,0.866025)
 node[right] {$L$};
\draw[thick] (-0.85,-0.866025)--(1.85,-0.866025)
 node[right] {$M$};
\draw[thick] (p)--(q);
\foreach \v in {a,b,c,d,e,f,r,s}
 \fill (\v) circle (1.1pt);
\fill (p) circle (1.6pt);
\fill (q) circle (1.6pt);
\node[below=6pt,inner sep=1pt] at (p) {$p$};
\node[below=6pt,inner sep=1pt] at (q) {$q$};
\node[above=2pt,inner sep=1pt] at (r) {$r$};
\node[below=3pt,inner sep=1pt] at (s) {$s$};
\node[above left] at (a) {$a$};
\node[left] at (b) {$b$};
\node[below left] at (c) {$c$};
\end{tikzpicture}
\caption{The two stars centred at $p,q$. The lines $L,M$ contain
opposite sides in each hexagon. This is a combinatorial diagram.}
\label{fig:two-stars}
\end{figure}
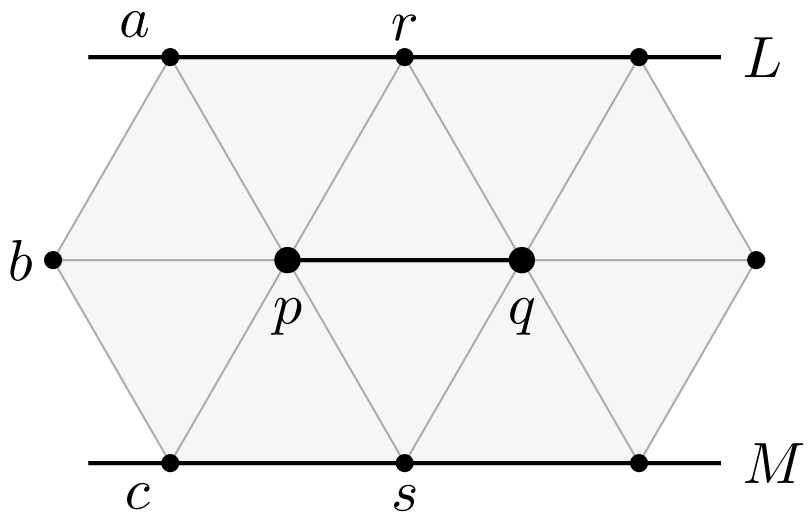

\begin{proof}
Suppose that $p,q$ are adjacent regular triple vertices, and let $pqr$ and $pqs$
be the two chambers incident to their common edge. Let $L$ be the third
arrangement line through $r$, besides $pr$ and $qr$, and let $M$ be
the third arrangement line through $s$, besides $ps$ and $qs$.

The lines $L,M$ contain opposite sides of each of the two hexagons.
Indeed, list the neighbours of $p$ cyclically as $q,r,a,b,c,s$.
Since $r,s$ are triple points, $L=ar$ and $M=cs$, which contain
opposite sides. The same argument applies at $q$ (Figure~\ref{fig:two-stars}). Lemma~\ref{lem:metric-star} therefore gives
\[
 R_p(L)=M,\qquad R_q(L)=M.
\]
Since both maps are involutions, $R_pR_q$ preserves $L$.

By Lemma~\ref{lem:metric-star}, $R_p$ sends $q$ to the opposite vertex $b$. Since $R_p$ fixes $p^\perp$ pointwise, $q\notin p^\perp$. Choose unit
representatives of $p,q$ whose angle $t$ satisfies $0<t<\pi/2$.
The product $R_pR_q$ is a rotation through $2t$ about the axis
perpendicular to $\operatorname{span}(p,q)$. Since $0<2t<\pi$, its only invariant real projective
line is $pq$. Indeed, the normal to any invariant plane must be a real
eigenvector, and the rotation axis is the only real eigenline.
This contradicts the invariance of $L$, since $r\in L$ and $r\notin pq$.
\end{proof}

It follows that every vertex lies within two edges of a nontriple vertex. Indeed, each neighbour of a regular triple vertex is a triple point with a nontriple neighbour.

\FloatBarrier
If the stars of two regular triple vertices share a boundary edge, exactly one line through each centre misses both endpoints of the edge. We shall compare the weights of these two lines.

\begin{lemma}\label{lem:third-weight}
Let $a,b$ be the weights of two lines bounding a chamber angle $\theta$ at a triple vertex $v$. Then $\theta$ is acute. For fixed $a,b$, the weight $d$ of the third line is a strictly decreasing function of $\theta$.
\end{lemma}

\begin{proof}
Let $\alpha,\beta,\gamma$ be the $\vee$-vectors corresponding to the weights $a,b,d$, respectively. Lift the chamber to the unit sphere at $u_v$ and let $x,y\in u_v^\perp$ be its unit tangent vectors along the sides issuing from $u_v$, with $x\perp\alpha$ and $y\perp\beta$. The third line does not separate these two rays, so by \eqref{conic-frame}
\[
 \lambda_v\cos\theta=x^TM_vy=(\gamma\cdot x)(\gamma\cdot y)>0.
\]
Thus $\theta<\pi/2$. On $u_v^\perp$, equation~\eqref{conic-frame} gives
\[
 \alpha\alpha^T+\beta\beta^T=\lambda_v I-\gamma\gamma^T.
\]
The determinant on the left is the squared area of the parallelogram spanned by $\alpha,\beta$, namely $ab\sin^2\theta$. The eigenvalues on the right are $\lambda_v$ and $\lambda_v-d$. Taking determinants and using $2\lambda_v=a+b+d$ gives
\[
 ab\sin^2\theta=\lambda_v(\lambda_v-d)=\frac{(a+b)^2-d^2}{4}.
\]
Since $\sin^2\theta$ increases strictly for $0<\theta<\pi/2$, the result follows.
\end{proof}

\begin{lemma}\label{lem:no-shared-side}
The stars of two distinct regular triple vertices cannot share a boundary edge.
\end{lemma}

\begin{proof}
Suppose that the stars at $p,q$ share the edge $AB$. The two chambers on this edge are $pAB$ and $qAB$. List the neighbours of $q$ cyclically as $A,B,C,A',B',C'$ (Figure~\ref{fig:shared-side}). Let $d_p$ be the weight of the third line through $p$, besides $pA,pB$, and define $d_q$ similarly. We will show that $d_q>d_p$ by comparing the marked chamber angles at $p$ and $C$.

Consider the four shaded chambers $pAB$, $qAB$, $qBC$ and $qAC'$. At each of $A,B,q$, three of these chambers occupy consecutive sectors at a triple vertex, so their angles there add up to $\pi$. In particular, $pA=AC'$ and $pB=BC$.

\begin{figure}[!ht]
\centering
\begin{tikzpicture}[scale=2.16,line cap=round,line join=round]
  \definecolor{ink}{HTML}{192A38}
  \definecolor{first}{HTML}{126798}
  \definecolor{second}{HTML}{B65925}
  \color{ink}
  \pgfmathsetmacro{\bendangle}{4}
  \pgfmathsetmacro{\sidelen}{0.5/sin(\bendangle)}
  \pgfmathsetmacro{\halfphi}{30-\bendangle}
  \pgfmathsetmacro{\halftheta}{acos(cos(\halfphi)-1/\sidelen)}
  \pgfmathsetmacro{\thirdlen}{\sidelen*sin(\halftheta)}
  \coordinate (p) at ({\sidelen*sin(\halfphi)-\thirdlen},0);
  \coordinate (q) at (0,0);
  \coordinate (A) at (150:1);
  \coordinate (B) at (210:1);
  \coordinate (C) at (270:1);
  \coordinate (D) at (-30:1);
  \coordinate (E) at (30:1);
  \coordinate (F) at (90:1);
  \def\upperarc{arc[start angle=90+\halftheta,end angle=120-\bendangle,radius=\sidelen]}
  \def\lowerarc{arc[start angle=-90-\halftheta,end angle=-120+\bendangle,radius=\sidelen]}
  \def\rightarc{arc[start angle=-60-\bendangle,end angle=-60+\bendangle,radius=\sidelen]}
  \def\leftarc{arc[start angle=180-\bendangle,end angle=180+\bendangle,radius=\sidelen]}
  \fill[first!10] (p) \upperarc --(C)
      arc[start angle=-120+\bendangle,end angle=-90-\halftheta,radius=\sidelen] --cycle;
  \fill[first!16] (A) \leftarc --(q)--cycle;
  \begin{scope}
    \clip (p) \upperarc --(C)
       arc[start angle=-120+\bendangle,end angle=-90-\halftheta,radius=\sidelen] --cycle;
    \filldraw[fill=second!12,draw=second,line width=.65pt] (p) circle[radius=.46];
  \end{scope}
  \begin{scope}
    \clip (C) \rightarc --(1,-1.55)
       --($(C)+({\sidelen*(cos(-110)-cos(-120+\bendangle))},{\sidelen*(sin(-110)-sin(-120+\bendangle))})$)
       arc[start angle=-110,end angle=-120+\bendangle,radius=\sidelen] --cycle;
    \filldraw[fill=second!12,draw=second,line width=.65pt] (C) circle[radius=.52];
  \end{scope}
  \draw[ink!70,line width=.72pt] (D)
      arc[start angle=-\bendangle,end angle=\bendangle,radius=\sidelen]
      arc[start angle=60-\bendangle,end angle=60+\bendangle,radius=\sidelen];
  \draw[ink!70,line width=.72pt] (A)--(D) (B)--(E);
  \draw[ink!90,line width=.9pt] (C)--(F)
      (p) arc[start angle=180,end angle=172,radius=\thirdlen]
      (p) arc[start angle=180,end angle=188,radius=\thirdlen];
  \draw[line width=1.04pt] (A) \leftarc;
  \draw[first,line width=1.16pt] (p) \upperarc (C) \rightarc;
  \draw[second,line width=1.16pt] (p) \lowerarc
      arc[start angle=-120+\bendangle,end angle=-110,radius=\sidelen];
  \foreach \v in {A,B,C,D,E,F} \fill (\v) circle[radius=.79pt];
  \foreach \v in {p,q} \fill (\v) circle[radius=1.04pt];
  \node at ($(p)+(.255,0)$) {$\theta$};
  \node at ($(C)+(.302,0)$) {$\varphi$};
  \node[above left,inner sep=2.8pt] at (A) {$A$};
  \node[below left,inner sep=2.8pt] at (B) {$B$};
  \node[below left,inner sep=2.8pt] at (C) {$C$};
  \node[right] at (D) {$A'$};
  \node[right] at (E) {$B'$};
  \node[above] at (F) {$C'$};
  \node[left] at (p) {$p$};
  \node at (.20,0) {$q$};
  \node[left] at ($(p)+(.016,-.435)$) {$d_p$};
  \node[right] at (0,-.565) {$d_q$};
\end{tikzpicture}
\caption{The four shaded chambers in stereographic projection. At $p$ and $C$ we compare the two blue lines $AC'$ and $A'C$ with the same line $pB=BC$.}
\label{fig:shared-side}
\end{figure}
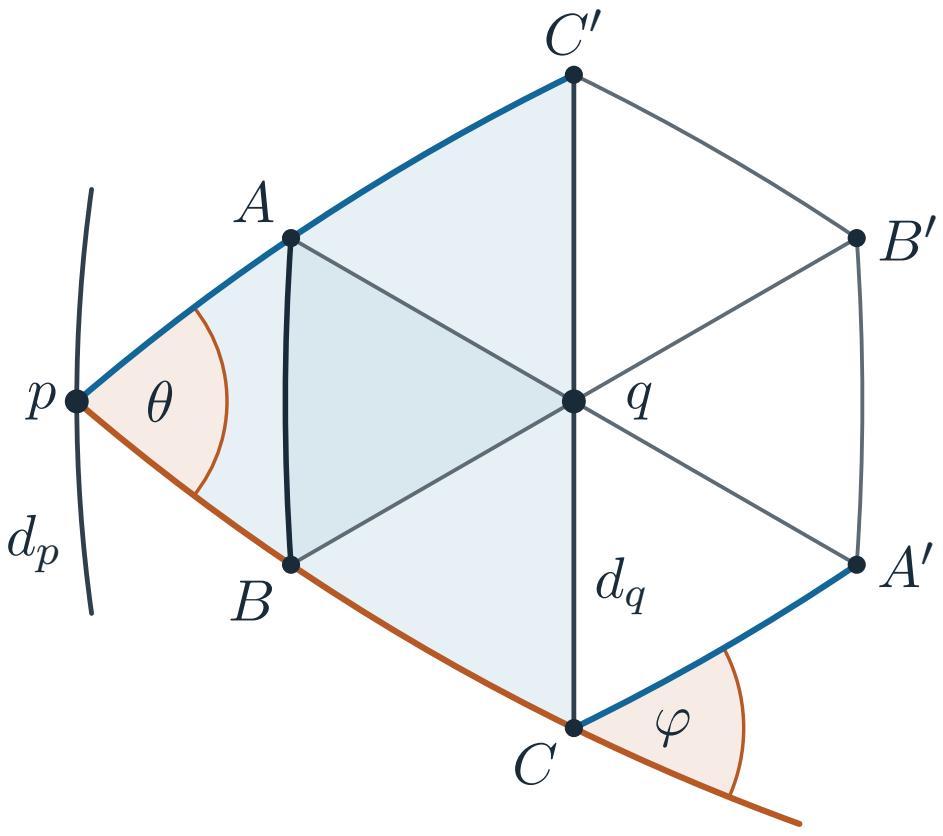

Put $\theta=\angle ApB$. Each chamber lifts to a triangle on the unit sphere, so its angle sum exceeds $\pi$ by the area of the triangle. Adding the angles of the four chambers and subtracting the three straight angles gives
\[
 \theta+\angle BCq+\angle AC'q>\pi.
\]
By Lemma~\ref{lem:metric-star}, the reflection $R_q$ sends the chamber $qAC'$ to $qA'C$, so $\angle AC'q=\angle A'Cq$. Since $C$ is triple, the chamber between $CA'$ and the continuation of $BC$ beyond $C$ has angle
\[
 \varphi=\pi-\angle BCq-\angle A'Cq<\theta.
\]

The two lines bounding $\varphi$ have the same weights as those bounding $\theta$. Indeed, $BC=pB$ and $\omega_{CA'}=\omega_{AC'}=\omega_{pA}$ by Corollary~\ref{cor:parallel-side-weights}. The third line at $C$ is $Cq$, of weight $d_q$. Hence Lemma~\ref{lem:third-weight} gives $d_q>d_p$. Interchanging $p$ and $q$ gives the opposite inequality.
\end{proof}

\begin{samepage}
\begin{proposition}\label{prop:disjoint-stars}
The stars of distinct regular triple vertices are disjoint.
\end{proposition}
\begin{proof}
If two stars meet, they have a common vertex $v$. By Lemma~\ref{lem:no-adjacent-regular-triple-vertices} their centres $p,q$ are not neighbours, so both are neighbours of $v$. In the cyclic list of six neighbours of $v$, the vertices $p,q$ cannot be consecutive, since consecutive neighbours are adjacent. If just one vertex $u$ separates them, the stars share the edge $vu$, contrary to Lemma~\ref{lem:no-shared-side}. Thus $p,q$ are opposite. Each of the other four neighbours of $v$ is then adjacent to $p$ or $q$, hence triple. So $v$ itself is regular, contradicting Lemma~\ref{lem:no-adjacent-regular-triple-vertices}.
\end{proof}
\end{samepage}

\FloatBarrier
\section{Counting vertices}\label{sec:count}

\begin{lemma}[Neighbours of a double point]\label{lem:double-neighbour}
In a simplicial arrangement of $n\ge8$ lines in $\RP^2$ other than a near-pencil, every double point has a neighbour of multiplicity at least four.
\end{lemma}

\begin{proof}
By \cite[Lemma~2.2 and Proposition~2.5]{stars}, a double point $d$ has four distinct neighbours, none of which is double. Suppose they are all triple, and label them $A,B,C,D$ in cyclic order. The star of $d$ is then a strictly convex quadrilateral $ABCD$ with $d=AC\cap BD$.

Put $P=AB\cap CD$. At each corner the diagonal enters the interior angle of the quadrilateral. Since $A$ and $D$ are triple, the other two sides of the chamber across $AD$ lie on $AB$ and $CD$. Its third vertex is therefore $P$. The chamber across $BC$ has the same third vertex. The chamber edges from $A$ to $B$, from $B$ to $P$ and from $P$ to $A$ form a closed circuit on the projective line $AB$. Thus $A,B,P$ are the only vertices on this line. Similarly, the only vertices on $AD$ are $A,D,Q$, where $Q=AD\cap BC$.

Any arrangement line other than the four sides and two diagonals avoids $A,B,C,D$, since all four are triple. It must therefore meet $AB$ at $P$ and $AD$ at $Q$. As $P$ and $Q$ are distinct, there is at most one such line. This gives $n\le7$, a contradiction.
\end{proof}

\begin{proof}[Proof of Theorem~\ref{thm:main}]
We may assume $n\ge8$. Let $r$ count the regular triple vertices and $c$ the triple vertices with a nontriple neighbour. Then $k=s+c+r$. By Proposition~\ref{prop:disjoint-stars}, the six neighbours of each regular triple vertex are counted by $c$, and no two regular triple vertices have a common neighbour. Thus
\begin{equation}\label{eq:regular-triple-neighbours}
 6r\le c.
\end{equation}

Recall that $H$ is the set of vertices of multiplicity at least four. Omit the double points from the cyclic list of vertices on each arrangement line. We claim that every vertex $z$ counted by $c$ is now consecutive to a vertex of $H$ on some line.

Indeed, if $z$ has no neighbour in $H$, it has a double neighbour $d$. By Lemma~\ref{lem:double-neighbour}, $d$ has a neighbour $h\in H$. Since consecutive neighbours of $d$ are adjacent, $z$ and $h$ must be opposite at $d$. They are therefore consecutive on their common line once $d$ is omitted.

Each $h\in H$ has at most two such neighbours on each of its $m(h)$ lines. Since $s=t_2+|H|=2|H|+E+3$ by \eqref{eq:excess}, we obtain
\begin{equation}\label{eq:triple-neighbours}
 c\le2\sum_{h\in H}m(h)=8|H|+2E=4(s-3)-2E.
\end{equation}
Combining \eqref{eq:regular-triple-neighbours} and \eqref{eq:triple-neighbours} gives
\[
 6k\le6s+7c\le34s-84-14E,\qquad\text{hence}\qquad 3k+7E\le17s-42.
\]

\filbreak
Dropping $7E$ and applying \eqref{eq:nontriple} already gives a linear upper bound for $k$ in terms of $n$, hence a bound on $n$ by \eqref{eq:global}. To obtain $186$, we retain this term and count ordered pairs of distinct lines. Using $\sum_x(m(x)-3)=-3$ from \eqref{eq:Melchior}, we get
\[
 n(n-1)=\sum_x m(x)(m(x)-1)=6k-15+\sum_x(m(x)-3)^2.
\]
Each nontriple vertex contributes $1$ to the last sum, with an additional $(m(h)-2)(m(h)-4)$ at each $h\in H$. Since $m(h)\le n/2$ by \eqref{eq:multiplicity-cap}, we obtain $n(n-1)\le6k+s-15+\frac{n-4}{2}E$. Substituting $7E\le17s-42-3k$ and multiplying by $14$ gives
\[
 3(n-32)k+14n(n-1)\le(17n-54)s-42(n+1).
\]
If $n\ge187$, the bounds $9k\ge n(n+3)+9$ and $s\le4n-3$ from Propositions~\ref{prop:global} and~\ref{prop:incidence} yield
\[
 n(n-4)(n-187)\le648-50n<0,
\]
a contradiction.
\end{proof}

\end{document}